\documentclass[12pt]{amsart}
\usepackage[margin=45pt]{geometry}

\usepackage[foot]{amsaddr}
\usepackage[english]{babel}
\usepackage{times}
\usepackage{amssymb}
\usepackage{dsfont}
\usepackage{xcolor}
\usepackage{tikz}
\usepackage{hyperref}\hypersetup{
    colorlinks=true,
    linkcolor=purple,
    filecolor=blue,      
    urlcolor=teal,
    }
\newtheorem{theorem}{Theorem}[section]
\newtheorem{proposition}[theorem]{Proposition}
\newtheorem{lemma}[theorem]{Lemma}
\newtheorem{definition}{Definition}

\newcommand{\E}{\mathbb{E}}
\newcommand{\Z}{\mathbb{Z}}
\renewcommand{\P}{\mathbb{P}}
\DeclareMathOperator{\Var}{Var}

\definecolor{lime}{HTML}{A6CE39}
\DeclareRobustCommand{\orcidA}{\href{https://orcid.org/0000-0003-3250-0408}{\begin{tikzpicture}
    \draw[lime,fill=lime] (0,0) circle[radius=0.16] node[white] {{\sffamily\tiny ID}};
    \draw[white,fill=white] (-0.0625,0.095) circle[radius=0.007];
\end{tikzpicture}}}

\begin{document}
\title{Graph reconstruction from the colours observed along a random walk}

\author[]{Tuan-Minh Nguyen\orcidA{}}
\address[T.-M. N.]{School of Mathematics, Monash University, 9 Rainforest Walk, Clayton 3800, Victoria, Australia}
\email{tuanminh.nguyen@monash.edu}

\begin{abstract}
We consider a simple random walk on an unknown connected simple graph with $n$ vertices. The vertices are coloured independently and uniformly at random from a set of $m$ colours, independently of the walk. We prove that, as $n\to\infty$, the graph can be reconstructed up to isomorphism from the sequence of colours observed along the walk, with probability tending to one uniformly over all such graphs and all starting vertices, if and only if $m/n^{4/3}\to\infty$. This addresses a question raised by Benjamini, Kozma, Lov\'asz, Romik and Tardos (2006).
\end{abstract}

\maketitle

\section{Introduction}\label{sec:intro}

A simple random walk on a finite connected graph almost surely traverses every edge infinitely often. If the sequence of visited vertices were observed exactly, the adjacency structure of the graph would be recovered. Suppose now that each vertex is assigned a colour and that we observe only the colour of the vertex visited at each step. Even with this coarser information, the graph can still be reconstructed with high probability, provided sufficiently many colours are available. This setting models the inference of network structure from trajectories recorded through a finite set of possible measurements. Benjamini, Kozma, Lov\'asz, Romik and Tardos \cite[Section~7, Problem~1]{BKLRT2006} asked how many colours are needed to recover an unknown graph from the sequence of colours observed along the walk, when the vertices are coloured at random. In this paper, we give a rigorous answer to this question.

\subsection{Description of the model and main result}\label{sec:model}

Let $G=(V,E)$ be a connected simple graph with $n\ge 3$ vertices, and fix a vertex $\rho\in V$. For $x,y\in V$, write $x\sim y$ when $x$ and $y$ are adjacent. Denote the set of neighbours of $x$ by $\mathcal{N}(x)$ and its degree by $\deg(x)=|\mathcal{N}(x)|$. Denote by $\Z_+$ the set of non-negative integers. Let $X=(X_j)_{j\in \Z_+}$ be a simple random walk on $G$ started at $\rho$. Its transition probabilities are given by
\begin{equation}\label{eq:transition}
P(x,y)=\frac{\mathds{1}_{\{x\sim y\}}}{\deg(x)} \quad\text{for } x,y\in V.
\end{equation}
For an integer $m\ge 1$, let $[m]:=\{1,\ldots,m\}$. Assign to each vertex $x$ a colour $\xi(x)$ drawn independently and uniformly from $[m]$. We assume that the colouring $\xi=(\xi(x))_{x\in V}$ is independent of $X$. Define the \textbf{colour observation process} $Y=(Y_j)_{j\in \Z_+}$ by $Y_j=\xi(X_j)$. For $\ell\ge1$, a \textbf{colour word} of length $\ell$ is a tuple $(a_1,\ldots,a_\ell)\in[m]^{\ell}$. Our goal is to recover the isomorphism class of $G$ from $Y$.

By construction, the colour observation process $Y$ can be seen as a random function of the walk $X$. 
In a related direction, Blackwell and Koopmans \cite{BlackwellKoopmans1957} and Gilbert \cite{Gilbert1959} studied when the law of a deterministic function of a finite Markov chain uniquely determines the underlying Markov chain up to relabelling of states. 
Another related problem is scenery reconstruction, introduced by Benjamini and Kesten \cite{BK1996,Kesten1996}, in which the graph is known and the goal is to recover its colouring \cite{Lindenstrauss1999,Matzinger1999,LoweMatzinger2002,M2005}; see also the surveys \cite{Kesten1998,dHS2006}.
In contrast to the above-mentioned problems, in our setting the graph $G$ is unknown, $Y$ is a random function of $X$, and we seek to recover the isomorphism class of $G$ from the colour observation process $Y$. Accordingly, we assess each reconstruction rule by its worst-case error probability over all graphs and starting vertices.

\begin{definition}\label{def:risk}
Let $U$ be a random variable uniformly distributed on $[0,1]$, which is independent of $\xi$ and $X$. A \textbf{reconstruction rule} $\widehat{G}$ has the form $\widehat{G}=g(Y,U)$, where $g$ is a measurable map from $[m]^{\Z_+}\times[0,1]$ to the set of isomorphism classes of connected simple $n$-vertex graphs. 

We write $[G]$ for the isomorphism class of $G$ and $\P_{G,\rho}$ for the joint law of $(\xi,X,U)$ when the walk on $G$ starts at $\rho$.
We define the \textbf{minimax reconstruction error} by
\begin{equation}\label{eq:risk}
\mathcal{R}_{n,m}:=\inf_{\widehat{G}}\sup_{G,\rho}\P_{G,\rho}\bigl(\widehat{G}\ne[G]\bigr),
\end{equation}
where the infimum runs over all reconstruction rules and the supremum runs over all connected simple $n$-vertex graphs $G$ and all $\rho\in V(G)$.
\end{definition}

For fixed $n$ and $m$, all vertices receive the same colour with probability $m^{1-n}$. Conditional on this event, the law of $Y$ is the same for every graph and starting vertex. Since there are at least two nonisomorphic connected simple graphs on $n\ge3$ vertices, every reconstruction rule has positive error probability on at least one graph. We therefore ask how $m$ must grow with $n$ for $\mathcal R_{n,m}$ to tend to zero.

\begin{theorem}\label{thm:main}
For every sequence of positive integers $m=m(n)$,
$$
\mathcal R_{n,m(n)}\rightarrow0
\quad\text{if and only if}\quad
\frac{m(n)}{n^{4/3}}\rightarrow\infty\quad\text{as $n\to\infty$}.
$$
If $m(n)/n^{4/3}\to0$, then $\mathcal R_{n,m(n)}\to1$.
\end{theorem}

\subsection{Literature review}
Benjamini and Lov\'asz~\cite{BL2002} asked which global properties of a graph can be inferred from local observations of a random process on it, for example from the returns of a simple random walk to a fixed vertex. Benjamini, Kozma, Lov\'asz, Romik and Tardos~\cite{BKLRT2006} studied which properties of a graph can be recovered from the sequence of return times of a simple random walk to a fixed vertex. They exhibited two nonisomorphic rooted trees for which the first return time to the root has the same distribution. They also showed that, on a vertex-transitive graph, one can estimate the spectral gap to within a constant factor from polynomially many returns. Benjamini and Kozma~\cite{BenjaminiKozma2013} showed that, for several independent simple random walks started at a vertex $\rho$ of an infinite recurrent graph, the times at which $\rho$ is occupied determine the number of walkers almost surely. Earlier, Feige~\cite{Feige1996} used return times to estimate the sizes of connected components in a randomised logarithmic-space algorithm for graph connectivity. Ben-Hamou, Oliveira and Peres~\cite{BHOP2018} estimated the numbers of vertices and edges by counting intersections of random walks and using the degrees of the vertices visited.

Following~\cite{BL2002}, Benjamini, Helman Tov and Zhukovskii~\cite{BHTZ2023} studied what can be inferred about a graph from the sequence of opinions at a single vertex in the noisy voter model. Using the frequency of repetitions in the observations, they showed that, for almost every value of the noise parameter, two independent uniformly chosen graphs on $[n]$ can be distinguished with probability tending to one as $n\to\infty$. Their statistic also distinguishes the two rooted trees in~\cite{BKLRT2006}. Crane, Holroyd and Russell~\cite[Example~1]{CHR2026} used the same trees to construct two Markov chains whose image processes have the same law. They showed that every coupling under which the image processes agree at all times is non-Markovian.

Bl{\aa}sten, Isozaki, Lassas and Lu~\cite[Theorem~1.6]{BILL2023} considered a single reversible random walk for which the times and locations of visits to a known subset of vertices are observed. Under a condition on the graph distances from those vertices, they proved that the observations determine the graph and the transition matrix almost surely, up to relabelling. Micali and Zhu~\cite{MZ2016} showed how to reconstruct the ball of a given radius around the starting state of a Markov chain from independent anonymous experiments. Within each experiment, the observer can recognise repeated visits to the same state.

Blackwell and Koopmans~\cite{BlackwellKoopmans1957} and Gilbert~\cite{Gilbert1959} studied the identifiability problem for deterministic functions of finite Markov chains, that is, which stationary finite Markov chains, observed through a deterministic function, produce a given law of the observed process. Later, Baum and Petrie~\cite{BaumPetrie1966} and Petrie~\cite{Petrie1969} studied statistical inference and identifiability for probabilistic functions of finite Markov chains, now known as hidden Markov models, in which the observations are drawn independently given the hidden states. In contrast, in our setting the colouring is drawn once, and conditional on the colouring, the observation process $Y$ is a deterministic function of $X$.

In scenery reconstruction, the graph is given and the aim is to recover its colouring. Sceneries observed along a random walk path were first studied by Kesten and Spitzer~\cite{KS1979} and, independently, by Borodin \cite{Borodin1979}, who considered the sums of the observed values, known as random walk in random scenery. Later, Keane and den Hollander~\cite{KdH1986} studied the ergodic properties of the observed colour sequence. The question of whether two sceneries can be distinguished was raised independently by Benjamini and by den Hollander and Keane; see the historical comments in~\cite{M2005}. Howard~\cite{Howard1996} studied the detection of defects in periodic sceneries on $\mathbb Z$. For two-colour sceneries on $\mathbb Z$ or $\mathbb Z^2$, Benjamini and Kesten~\cite{BK1996} showed that a fixed scenery can be distinguished from almost every scenery under the uniform product measure by observing the colours along a simple random walk. Kesten~\cite{Kesten1996} proved that, for almost every scenery with at least five colours, a change of colour at a single site can be detected almost surely, and asked whether this remains true with fewer colours. This question led to the scenery reconstruction problem. Matzinger~\cite{Matzinger1999} reconstructed almost every three-colour scenery observed along a simple random walk. Matzinger~\cite{M2005} showed that, when each site of $\mathbb Z$ is independently assigned one of two colours with equal probability, the scenery can be reconstructed almost surely up to translation and reflection. In contrast, Lindenstrauss~\cite{Lindenstrauss1999} exhibited sceneries on $\mathbb Z$ that cannot be reconstructed, so such results can only hold for typical sceneries. L\"owe and Matzinger~\cite{LoweMatzinger2002} proved reconstruction on $\mathbb Z^2$ when the number of colours is large enough. Matzinger and Rolles~\cite{MatzingerRolles2003} showed that reconstruction remains possible when each observation is wrong with a small probability. L\"owe, Matzinger and Merkl~\cite{LMM2004} extended reconstruction to random walks on $\mathbb Z$ with bounded jumps, provided the number of colours exceeds the number of possible jump sizes. See~\cite{Kesten1998,dHS2006} for surveys.

A different reconstruction problem, in which a graph, possibly with random vertex labels, is recovered from its neighbourhoods of a given radius, is graph shotgun assembly, introduced by Mossel and Ross~\cite{MosselRoss2019}. For random vertex labels, Ding and Liu~\cite{DingLiu2023} determined the threshold for the radius in the lattice labelling model, and Przykucki, Roberts and Scott~\cite{PRS2022} showed that almost every $q$-colouring of the $n$-dimensional hypercube can be reconstructed from the colourings of its balls of radius one when $q\ge n^{2+\varepsilon}$. For Erd\H{o}s--R\'enyi graphs, reconstruction thresholds were studied by Gaudio and Mossel~\cite{GaudioMossel2022}, Huang and Tikhomirov~\cite{HuangTikhomirov}, and Johnston, Kronenberg, Roberts and Scott~\cite{JKRS2025}; see also~\cite{BFM2020} for random jigsaw puzzles.

In Theorem~\ref{thm:main}, we determine the threshold for the number of colours needed to recover an unknown graph from the sequence observed along a simple random walk.

\subsection{Sketch of the proof}\label{sec:sketch}

To prove Theorem~\ref{thm:main}, we bound the minimax reconstruction error $\mathcal R_{n,m}$ from above and below. For the upper bound, we construct a reconstruction rule whose error tends to zero uniformly over all graphs and starting vertices when $m/n^{4/3}\to\infty$. For the lower bounds, we show that $\mathcal R_{n,m}$ is bounded away from zero whenever $m/n^{4/3}$ remains bounded, and that $\mathcal R_{n,m}$ tends to one when $m/n^{4/3}\to0$.

{\bfseries Upper bound:}
For $a\in[m]$, let $V_a=\{v\in V:\xi(v)=a\}$ be the set of vertices of colour $a$. We call $a$ a singleton colour if $|V_a|=1$. A fixed set of four vertices is monochromatic with probability $m^{-3}$. By the union bound, the probability that some $V_a$ contains at least four vertices is at most $\binom n4m^{-3}$, which tends to zero when $m/n^{4/3}\to\infty$. We prove in Lemma~\ref{lem:good} that the other conditions on the colouring needed for reconstruction also hold with probability tending to one, uniformly over $G$. If $\xi$ satisfies all these conditions, we say that $\xi$ is good (see Definition~\ref{def:good-colouring}).

With the colouring fixed, we apply the ergodic theorem to the Markov chain of tuples $(X_j,\ldots,X_{j+\ell})$, for $j\ge0$. For every starting vertex, the empirical frequencies of colour words in $Y$ converge almost surely to their stationary probabilities. In Proposition~\ref{prop:short}, we use the stationary probabilities of words of length two to determine, for all colours $a$ and $b$, the number of ordered pairs $(u,v)$ of adjacent vertices with $\xi(u)=a$ and $\xi(v)=b$, denoted by $e_{ab}$. If the colouring is good, the smallest positive probability among these words is equal to $1/(2|E|)$, since some edge joins vertices of singleton colours. Using the stationary probabilities of words of length three, we test, for each colour $a$, whether there is a colour $b$ with $e_{ab}=1$ such that the unique vertex of $V_a$ with a neighbour of colour $b$ has degree $\sum_{v\in V_a}\deg(v)$. In this way, we identify the singleton colours.

The vertices of singleton colour serve as reference points: whenever $Y_j$ is a singleton colour, we know the position $X_j$ of the walk. For each remaining colour $a$, we recover $|V_a|$ and determine which vertices of $V_a$ are adjacent to each vertex of singleton colour, up to a permutation of $V_a$. Using this information and, when $|V_a|=2$, the degrees of the two vertices of $V_a$, which we also recover from words of length at most three, we partition $V_a$ into parts whose vertices have identical neighbours outside $V_a$. We then use the stationary probabilities of colour words of length at most four to recover the edges joining vertices of different colours. A word $(c,a,b,d)$ with singleton colours $c$ and $d$ occurs exactly when the walk moves from the vertex of colour $c$ through $V_a$ and $V_b$ to the vertex of colour $d$. There are $e_{aa}/2$ edges within $V_a$. To recover them, we use this number and the degrees of the vertices that form parts of size one, with all degrees measured in the subgraph induced by $V_a$. We thus recover $G$ up to isomorphism.

{\bfseries Lower bound:}
In Section~\ref{sec:lower}, we construct a family of pairwise nonisomorphic connected graphs $G_t$ on $n$ vertices, where $t$ ranges over a set $\mathcal T_n$ of consecutive integers whose number of elements tends to infinity as $n\to\infty$. We show in Section~\ref{sec:switch} that, for $t,t+1\in\mathcal T_n$, a Godsil--McKay switch~\cite{GM1982} on a suitable set of four vertices of $G_t$ produces a graph isomorphic to $G_{t+1}$. For every colouring under which the four vertices have the same colour, the switch preserves the law of $Y$ given this colouring, for a walk started at a fixed vertex outside that set.

For each set used to switch from $G_t$ to $G_{t+1}$, which we call a switching set, we consider the law of $Y$ conditional on that set being monochromatic, and we average these laws over all switching sets. We do the same in $G_{t+1}$ using the switching sets for the reverse switch. The two averaged laws coincide, and we call this law the common law. In either graph, it is the law of $Y$ when the probability of each colouring is multiplied by the number of monochromatic switching sets and divided by the expected number of such sets under independent uniform colouring. We bound the variance of this ratio by counting pairs of switching sets that share at least two vertices. Near the threshold, the main contribution comes from pairs of identical sets and is of order $m^3/n^4$, the inverse of the expected number of monochromatic switching sets.

Since $G_t$ and $G_{t+1}$ are nonisomorphic, the probabilities that a reconstruction rule returns $[G_t]$ and $[G_{t+1}]$ under the common law sum to at most one. When $m\le Bn^{4/3}$ for fixed $B>0$, the variance stays bounded. We use this bound to compare the error probabilities under the common law with those under independent uniform colouring. We conclude that every reconstruction rule has error probability bounded away from zero on at least one of the two graphs.

When $m/n^{4/3}\to0$, the variance tends to zero. We compare the laws of $Y$ for $G_t$ and $G_{t+1}$ under independent uniform colouring with the common law, and show that the total variation distance between these two laws tends to zero uniformly over $t$ with $t,t+1\in\mathcal T_n$. We fix an integer $L\ge1$. For all sufficiently large $n$, the set $\mathcal T_n$ contains $L$ consecutive integers, and we consider the $L$ graphs $G_t$ with these indices. By the triangle inequality, the law of $Y$ for each of these graphs is close in total variation to the law for the first one. We fix a reconstruction rule. Under that first law, the probabilities that the rule returns the isomorphism classes of the $L$ graphs, which are distinct, sum to at most one. Hence the average of the success probabilities over the $L$ graphs is at most $1/L$ plus a term that tends to zero as $n\to\infty$, uniformly over reconstruction rules. Since the worst-case error probability of every rule is at least one minus this average, the limit inferior of $\mathcal R_{n,m}$ is at least $1-1/L$. Letting $L\to\infty$, we conclude that $\mathcal R_{n,m}\to1$.
\subsection*{Use of AI and Lean formalisation}
ChatGPT Edu (GPT-6.1 Sol) was used in part to assist with sketching the proof. The author carefully verified and rewrote any material suggested by ChatGPT and remains solely responsible for all mathematical content in this paper. The proof of Theorem~\ref{thm:main} was formalised in Lean~4.33.1 with Mathlib via Open Math OS (SAIR Foundation). The Lean formalisation is available at
\begin{center}
\url{https://github.com/tuan-minh-nguyen/Graph-Reconstruction}.
\end{center}

\section{Reconstruction from words of length at most four}\label{sec:upper}

Recall that $V_a=\{v\in V:\xi(v)=a\}$ is the set of vertices of colour $a\in [m]$. Recall that $a$ is called a singleton colour if $|V_a|=1$. For each singleton colour $a$, let $x_a\in V$ denote the unique vertex of colour $a$.

\subsection{Good colouring}\label{sec:good}

\begin{definition}\label{def:good-colouring}
    We say that the colouring $\xi$ is \textbf{good} if the following conditions hold true:
\begin{enumerate}
    \item[(i)] $|V_a|\le3$ for every colour $a\in[m]$.
    \item[(ii)] There is an edge whose endpoints have singleton colours. For every $v\in V$, there is at least one colour that occurs exactly once among the neighbours of $v$.
    \item[(iii)] Let $u,v$ be distinct vertices of the same colour. At least one vertex of singleton colour outside $\{u,v\}$ is adjacent to $u$ or $v$. If $u$ and $v$ have the same neighbours of singleton colour, then at most one vertex outside $\{u,v\}$ is adjacent to exactly one of them, that is, $\big|\big(\mathcal{N}(u)\triangle\mathcal{N}(v)\big)\setminus\{u,v\}\big|\le1$, where $\triangle$ denotes symmetric difference.
    \item[(iv)] Let $T$ consist of three vertices of the same colour. Every vertex in $T$ has a neighbour outside $T$. Each vertex $x$ outside $T$ with a neighbour in $T$ has the same neighbours in $T$ as some vertex $y$ of singleton colour (possibly $y=x$), that is, $\mathcal{N}(x)\cap T=\mathcal{N}(y)\cap T$.
\end{enumerate}
\end{definition}

\begin{lemma}\label{lem:good}
If $m=m(n)$ satisfies $m/n^{4/3}\to\infty$, then the colouring $\xi$ is good with probability tending to one, uniformly over all connected simple $n$-vertex graphs.
\end{lemma}

\begin{proof}
Fix a connected simple graph $G$ on $n\ge3$ vertices. In this proof, let $\P$ denote the law of $\xi$. We bound the probability that each condition in Definition~\ref{def:good-colouring} fails and then apply the union bound.

\textbf{Condition (i).}
A fixed set of four vertices is monochromatic with probability $m^{-3}$. By the union bound over all sets of four vertices, the probability that (i) fails is at most $\binom n4m^{-3}$.

\smallskip
\textbf{Condition (ii).}
Fix an edge of $G$. If no edge has two endpoints of singleton colours, at least one endpoint of the fixed edge shares its colour with another vertex. By the union bound over the two endpoints and the other $n-1$ vertices for each endpoint, the probability of this event is at most $2(n-1)/m$.

For the second assertion, fix a vertex $v$. If $\deg(v)=1$, the colour of its sole neighbour occurs exactly once among its neighbours. If $\deg(v)=2$, the assertion fails at $v$ exactly when its two neighbours have the same colour, which has probability $1/m$.

If $\deg(v)\ge3$, fix three distinct neighbours $u_1,u_2,u_3$ of $v$. The probability that all three have the same colour is $m^{-2}$. If exactly two have the same colour, say $\xi(u_1)=\xi(u_2)\ne\xi(u_3)$, then failure at $v$ requires a fourth neighbour $y$ with $\xi(y)=\xi(u_3)$. For each fixed $y$, the equalities $\xi(u_1)=\xi(u_2)$ and $\xi(y)=\xi(u_3)$ hold together with probability $m^{-2}$. Summing over the three choices of the pair and the choices of $y$, we obtain a bound of $3n/m^2$. If the three colours are distinct and the assertion fails at $v$, then $v$ has three distinct neighbours $y_1,y_2,y_3$ outside $\{u_1,u_2,u_3\}$ with $\xi(y_i)=\xi(u_i)$ for $1\le i\le3$. For each such choice, the three equalities hold together with probability $m^{-3}$, and there are at most $n^3$ choices. Summing over $v$, we bound the probability of failure of the second assertion in (ii) by
\begin{equation*}
\frac{n}{m}+\frac{n(1+3n)}{m^2}+\frac{n^4}{m^3}.
\end{equation*}

\smallskip
\textbf{Condition (iii).}
Fix distinct vertices $u,v$ and two distinct vertices $x,y$ outside $\{u,v\}$. By independence, $\P(\xi(x)=\xi(y)\mid\xi(u)=\xi(v))=1/m$. Conditional on $\xi(u)=\xi(v)$ and on distinct fixed values of $\xi(x)$ and $\xi(y)$, if both colours occur at least twice, there are distinct vertices $x',y'$ outside $\{x,y\}$ with $\xi(x')=\xi(x)$ and $\xi(y')=\xi(y)$. Given $\xi(u)=\xi(v)$, the common colour of $u$ and $v$ is uniform on $[m]$ and independent of the colours of the other vertices. Hence, for each fixed ordered pair $(x',y')$, the conditional probability of these equalities is zero if $\{x',y'\}=\{u,v\}$, since then $\xi(x')=\xi(y')$, and is $m^{-2}$ otherwise. Since there are at most $n^2$ choices of $(x',y')$, we obtain
\begin{equation}\label{eq:two-singletons}
\P\bigl(|V_{\xi(x)}|\ge2,\ |V_{\xi(y)}|\ge2\mid \xi(u)=\xi(v)\bigr)\le\frac1m+\frac{n^2}{m^2}.
\end{equation}

For the second assertion in (iii), if $\big(\mathcal{N}(u)\triangle\mathcal{N}(v)\big)\setminus\{u,v\}$ contains at least two vertices, choose two of them. If the assertion fails for $u,v$, then $\xi(u)=\xi(v)$ and both chosen vertices have colours that occur at least twice. Indeed, a chosen vertex of singleton colour would be a neighbour of exactly one of $u,v$, so $u$ and $v$ would not have the same neighbours of singleton colour. For the first assertion, if $\big(\mathcal{N}(u)\cup\mathcal{N}(v)\big)\setminus\{u,v\}$ contains at least two vertices, again choose two of them. Failure of the first assertion also requires $\xi(u)=\xi(v)$ and both chosen vertices to have colours that occur at least twice. Using~\eqref{eq:two-singletons}, $\P(\xi(u)=\xi(v))=1/m$ and the union bound over the $\binom n2$ pairs $\{u,v\}$, we bound the probability of failure in these two cases by $2\binom n2 m^{-1}(m^{-1}+n^2m^{-2})$.

It remains to bound the probability of failure of the first assertion when $\big(\mathcal{N}(u)\cup\mathcal{N}(v)\big)\setminus\{u,v\}$ has exactly one vertex. This set is nonempty by connectedness and $n\ge3$. If $u\sim v$, then both endpoints have degree at most two. There are at most $n$ edges with both endpoints of degree at most two, by summing the degrees in the subgraph induced by those vertices. By the union bound, the probability that the endpoints of some such edge have the same colour is at most $n/m$.

If $u\not\sim v$, then $u$ and $v$ each have degree one and share a neighbour. For $x\in V$, let $L_x$ be the set of its neighbours of degree one. Failure in this case requires a vertex $x$, the common neighbour of $u$ and $v$, whose colour occurs at least twice and for which $L_x$ contains a monochromatic pair. After conditioning on all colours except $\xi(x)$, we know whether $L_x$ contains a monochromatic pair, since $x\notin L_x$. The conditional probability that $x$ shares its colour with another vertex is at most $(n-1)/m$. Using the union bound over $x$ and over pairs in $L_x$, we obtain
\begin{equation*}
\begin{aligned}
&\P\bigl(\text{there is an $x\in V$ with $|V_{\xi(x)}|\ge2$ and a monochromatic pair in $L_x$}\bigr)\\
&\quad\le \frac{n-1}{m}\sum_{x\in V}\min\left\{1,\frac{\binom{|L_x|}2}{m}\right\}\le \frac{n-1}{m^{3/2}}\sum_{x\in V}|L_x|\le \frac{n^2}{m^{3/2}}.
\end{aligned}
\end{equation*}
For the last two inequalities, we use $\min\{1,\binom{s}{2}/m\}\le s/\sqrt m$ and the fact that each vertex of degree one belongs to exactly one $L_x$.

\smallskip
\textbf{Condition (iv).}
Fix one neighbour of each vertex before assigning the colours. If a vertex in a set $T$ of size three has all its neighbours in $T$, then $T$ contains that vertex and its chosen neighbour. There are at most $n(n-2)$ such triples, and each is monochromatic with probability $m^{-2}$. Thus the probability of failure of the first assertion in (iv) is at most $n(n-2)/m^2$.

For the second assertion, fix a set $T$ of size three. For each nonempty subset of $T$ that occurs as $\mathcal{N}(x)\cap T$ for some $x$ outside $T$, choose one such vertex $x$. There are at most seven chosen vertices. If each has a singleton colour, then the second assertion holds for $T$, since every vertex outside $T$ with a neighbour in $T$ has the same neighbours in $T$ as one of the chosen vertices. Since each chosen $x$ lies outside $T$, we have $\P(\xi(x)=\xi(z)\mid T\text{ is monochromatic})=1/m$ for every $z\ne x$. By the union bound, conditional on $T$ being monochromatic, the probability that at least one chosen vertex shares its colour with another vertex is at most $7(n-1)/m$. Multiplying by $\P(T\text{ is monochromatic})=m^{-2}$ and summing over $T$, we bound the probability of failure of the second assertion by $7\binom n3(n-1)/m^3$.

Combining the bounds for (i)--(iv) and using $n/m^2\le n/m$ and $n^2/m^2\le n^2/m^{3/2}$, which hold since $m\ge1$, we obtain that, for some constant $C\in (0,\infty)$,
\begin{equation*}
\P\bigl(\text{at least one of \textup{(i)--(iv)} fails}\bigr)\le C\left(\frac{n}{m}+\frac{n^2}{m^{3/2}}+\frac{n^4}{m^3}\right).
\end{equation*}
The bound is uniform over $G$, and each term tends to zero when $m/n^{4/3}\to\infty$.
\end{proof}

\subsection{Recovery of the graph}\label{sec:recovery}

Fix the colouring $\xi$. Note that the stationary distribution of $X$ is given by $\pi(x)=\deg(x)/(2|E|)$ and the walk is reversible, i.e.
$$
\pi(x)P(x,y)=\pi(y)P(y,x)\quad\text{for all }  x,y\in V.
$$
Let $\P_\pi$ denote the law of the walk started with distribution $\pi$. For a colour word $(a_0,\ldots,a_\ell)$ of length $\ell+1$, we define its stationary probability by
\begin{equation}\label{eq:word}
p(a_0,\ldots,a_\ell):=\P_\pi\bigl(Y_0=a_0,\ldots,Y_\ell=a_\ell\bigr).
\end{equation} 
For $\ell\ge1$, using \eqref{eq:transition}, we note that
\begin{equation}\label{eq:word-sum}
2|E|p(a_0,\ldots,a_\ell)
=\sum_{\substack{(x_0,\ldots,x_\ell)\in V_{a_0}\times\cdots\times V_{a_\ell}\\
x_i\sim x_{i+1}\ \text{for }0\le i<\ell}}
\prod_{i=1}^{\ell-1}\frac1{\deg(x_i)}.
\end{equation}

For $\ell\ge0$, the process $(X_j,\ldots,X_{j+\ell})_{j\ge0}$ is a finite irreducible Markov chain on the vertex sequences $(x_0,\ldots,x_\ell)$ with $x_i\sim x_{i+1}$ for $0\le i<\ell$, and it is stationary under $\P_\pi$.
Fix a colour word $(a_0,\ldots,a_\ell)$.
By the definition of $Y$, we have
$$\{(Y_j,\ldots,Y_{j+\ell})=(a_0,\ldots,a_\ell)\}=\{\xi(X_{j+i})=a_i\text{ for every }0\le i\le\ell\}.$$
The indicator of the event $\{(Y_j,\ldots,Y_{j+\ell})=(a_0,\ldots,a_\ell)\}$ is thus a function of  $(X_j,\ldots,X_{j+\ell})$, and its expectation under $\P_\pi$ is the stationary probability $p(a_0,\ldots,a_\ell)$ defined in~\eqref{eq:word}. Applying the ergodic theorem for finite irreducible Markov chains \cite[Theorem~1.10.2]{N1997} to this function, we obtain, for every starting vertex,
\begin{equation}\label{eq:word-frequency}
\lim_{L\to\infty}\frac1L\sum_{j=0}^{L-1}\mathds{1}_{\{(Y_j,\ldots,Y_{j+\ell})=(a_0,\ldots,a_\ell)\}}=p(a_0,\ldots,a_\ell)\quad\text{almost surely}.
\end{equation}

\begin{proposition}\label{prop:short}
Let $G$ be a connected simple graph on $n\ge3$ vertices with a good colouring $\xi$. The stationary probabilities of colour words of length at most four determine $G$ up to isomorphism.
\end{proposition}

\begin{proof}
\textbf{Step 1. Identify the singleton colours.}
Since $\pi$ is positive on $V$, a colour $a\in [m]$ occurs in the graph exactly when $p(a)>0$. For $a,b\in[m]$, let $e_{ab}:=|\{(u,v)\in V_a\times V_b:u\sim v\}|$. By~\eqref{eq:word-sum} with $\ell=1$ and the definition of $e_{ab}$,
\begin{equation}\label{eq:colour-pair-counts}
2|E|p(a,b)=e_{ab}, \quad \sum_{b\in[m]}e_{ab}=\sum_{v\in V_a}\deg(v).
\end{equation}
By Condition~(ii), there is an edge between vertices of singleton colours, and the corresponding $e_{ab}$ is equal to one. Thus, since the numbers $e_{ab}$ are nonnegative integers, the smallest positive value of $p(a,b)$ over $a,b\in[m]$ is $1/(2|E|)$, from which we recover $2|E|$ and every $e_{ab}$.

For $v\in V$, let $q_v$ be the vector with entries $q_v(b)=|\mathcal N(v)\cap V_b|/\deg(v)$ for $b\in[m]$. For each $a$ with $V_a\ne\varnothing$, we define the matrix $M_a$ with entries
\begin{equation}\label{eq:gram}
M_a(b,c):=2|E|p(b,a,c)=\sum_{v\in V_a}\deg(v)q_v(b)q_v(c)\quad \text{for } b,c\in[m],
\end{equation}
where we used~\eqref{eq:word-sum} in the second identity, grouping the terms by the middle vertex.

We claim that a colour $a$ with $V_a\ne\varnothing$ is a singleton colour exactly when there is a colour $b$ such that
\begin{equation}\label{eq:singleton-test}
e_{ab}=1\quad\text{and}\quad M_a(b,b)\sum_{c\in[m]}e_{ac}=1.
\end{equation}
All quantities in~\eqref{eq:singleton-test} are known, so we can identify the singleton colours by this criterion. If $V_a=\{v\}$, then by Condition~(ii) some colour $b$ occurs exactly once among the neighbours of $v$. For this $b$, we have $e_{ab}=1$ and $M_a(b,b)=\deg(v)q_v(b)^2=1/\deg(v)$, while $\sum_{c\in[m]}e_{ac}=\deg(v)$ by~\eqref{eq:colour-pair-counts}, so~\eqref{eq:singleton-test} holds. Conversely, suppose that~\eqref{eq:singleton-test} holds for some $b$. Since $e_{ab}=1$, exactly one vertex $v\in V_a$ has a neighbour of colour $b$, and it has exactly one such neighbour. Hence $M_a(b,b)=1/\deg(v)$ by~\eqref{eq:gram}. Using~\eqref{eq:singleton-test} and~\eqref{eq:colour-pair-counts}, we obtain $\sum_{u\in V_a}\deg(u)=\deg(v)$. Since every vertex has positive degree, we conclude that $V_a=\{v\}$.

\medskip

\textbf{Step 2. Recover $|V_a|$ and the neighbours of singleton colour.}
Fix a colour $a$ with $|V_a|\ge2$. By Condition~(i), we note that $|V_a|\in \{2,3\}$. For each singleton colour $b$, let $S_b=\mathcal N(x_b)\cap V_a$. By the definition of $e_{ab}$ and~\eqref{eq:gram}, for singleton colours $b,c$ we have
\begin{equation}\label{eq:anchor-gram}
|S_b|=e_{ab}, \quad M_a(b,c)=\sum_{v\in S_b\cap S_c}\frac1{\deg(v)}.
\end{equation}
In particular, $S_b\cap S_c=\varnothing$ exactly when $M_a(b,c)=0$. Since
\begin{equation*}
M_a(b,b)-M_a(b,c)=\sum_{v\in S_b\setminus S_c}\frac1{\deg(v)},
\end{equation*}
we have $S_b\subseteq S_c$ exactly when $M_a(b,b)=M_a(b,c)$. Applying this criterion in both directions and using the symmetry of $M_a$, we have $S_b=S_c$ exactly when $M_a(b,b)=M_a(b,c)=M_a(c,c)$. Thus, for all singleton colours $b$ and $c$, we know $|S_b|$ and whether $S_b\cap S_c=\varnothing$, $S_b\subseteq S_c$ or $S_b=S_c$.

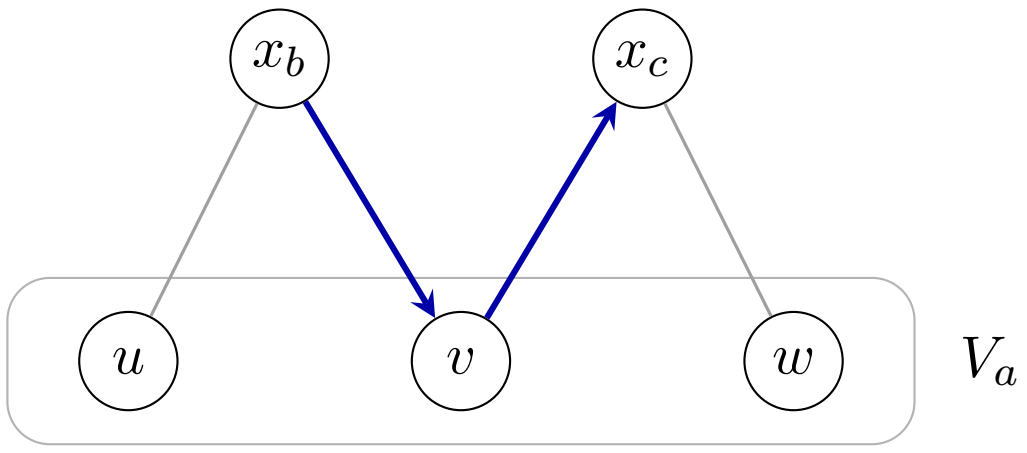
\begin{figure}[ht]
\centering
\begin{tikzpicture}[
    x=1cm,y=1cm,
    present/.style={draw=blue!65!black,line width=1.15pt,->,>=stealth},
    other/.style={draw=gray!75,line width=.6pt},
    vertex/.style={circle,draw=black,fill=white,inner sep=1pt,minimum size=6.5mm,font=\small}
]
  \draw[gray!60,rounded corners=8pt] (-3,-.55) rectangle (3,.55);
  \node[font=\small] at (3.5,0) {$V_a$};
  \node[vertex] (u) at (-2.2,0) {$u$};
  \node[vertex] (v) at (0,0) {$v$};
  \node[vertex] (w) at (2.2,0) {$w$};
  \node[vertex] (xb) at (-1.2,2) {$x_b$};
  \node[vertex] (xc) at (1.2,2) {$x_c$};
  \draw[other] (xb)--(u) (xc)--(w);
  \draw[present] (xb)--(v);
  \draw[present] (v)--(xc);
\end{tikzpicture}
\caption{Vertices $x_b$ and $x_c$ of singleton colours $b$ and $c$, and $V_a=\{u,v,w\}$; only the edges joining $x_b$ or $x_c$ to $V_a$ are drawn. Here $S_b=\{u,v\}$ and $S_c=\{v,w\}$. We have $(Y_j,Y_{j+1},Y_{j+2})=(b,a,c)$ exactly when $(X_j,X_{j+1},X_{j+2})=(x_b,v,x_c)$ (bold path). Hence $M_a(b,c)=1/\deg(v)$ by~\eqref{eq:anchor-gram}.}
\label{fig:anchors}
\end{figure}

If $|V_a|=3$, then by Condition~(iv) each $v\in V_a$ has a neighbour $x$ outside $V_a$, and there is a singleton colour $b$ with $\mathcal N(x_b)\cap V_a=\mathcal N(x)\cap V_a$. Hence $v\in S_b$, and the union of the $S_b$ is $V_a$. Since each $S_b$ is contained in $V_a$, the union has size three exactly when $|V_a|=3$.

We now decide whether the union has size three. If some $S_b$ has size three, the union has size three. If every $S_b$ has size at most two and some $S_c$ has size two, the union has size three exactly when some $S_b$ contains a vertex outside $S_c$, that is, when $M_a(b,b)>M_a(b,c)$ for some singleton colour $b$. If every $S_b$ has size at most one, the union has size three exactly when there are three distinct sets of size one. We count these sets using the criterion for $S_b=S_c$ above. We thus determine whether $|V_a|=2$ or $|V_a|=3$.

The empty sets and the sets equal to $V_a$ are determined by their sizes. If $|V_a|=2$, two sets of size one contain the same vertex exactly when they are equal, which we decide using the criterion for $S_b=S_c$. If $|V_a|=3$, we associate to each set of size one its unique element and to each set of size two the unique element of its complement in $V_a$. Two sets of the same size specify the same vertex exactly when they are equal, which we again decide using the criterion for $S_b=S_c$. A set $S_b$ of size one and a set $S_c$ of size two specify the same vertex exactly when they are disjoint, which by~\eqref{eq:anchor-gram} is equivalent to $M_a(b,c)=0$. We thus recover all the sets $S_b$ up to a common permutation of $V_a$: for two graphs as in Proposition~\ref{prop:short}, there is a bijection between their sets $V_a$ that maps each set $S_b$ in the first graph to the set $S_b$ in the second graph.

\textbf{Step 3. Partition each $V_a$.}
For each $a$ with $V_a\ne\varnothing$, we recover a partition of $V_a$ whose parts consist of vertices with identical neighbours outside $V_a$. For each part $U$, we also recover its weight
\begin{equation*}
w_U:=\sum_{v\in U}\frac{1}{\deg(v)}.
\end{equation*}

For $|V_a|\ge2$, we use the sets $S_b$ defined for $a$ in Step~2. First suppose that $|V_a|=3$. We put two vertices in the same part when they have the same neighbours of singleton colour. By Step~2, we know this partition. For every $x\notin V_a$ with $\mathcal N(x)\cap V_a\ne\varnothing$, by Condition~(iv) there is a singleton colour $c$ with $\mathcal N(x)\cap V_a=S_c$. Since each $S_c$ is a union of parts, vertices in the same part have identical neighbours outside $V_a$.

For a part $U$, let $C_U$ be the set of singleton colours $b$ with $U\subseteq S_b$. Since the union of the $S_b$ is $V_a$ by Step~2, the sets $C_U$ are nonempty, and by the definition of the partition they are pairwise distinct. For each other part $W$ with $C_U\nsubseteq C_W$, we choose a colour in $C_U\setminus C_W$. There are at most two such parts. If there are none, we choose any colour in $C_U$. Denote the chosen colours by $b,c$, repeating the colour if only one is chosen. By construction and~\eqref{eq:anchor-gram}, we have
\begin{equation*}
S_b\cap S_c=\bigcup_{W:\,C_U\subseteq C_W}W, \quad w_U=M_a(b,c)-\sum_{W:\,C_U\subsetneq C_W}w_W.
\end{equation*}
Indeed, a part $W$ is contained in $S_b\cap S_c$ exactly when $b,c\in C_W$, and by the choice of $b$ and $c$, this holds exactly when $C_U\subseteq C_W$. We first recover $w_U$ for each part $U$ such that no other $C_{U'}$ strictly contains $C_U$. We then use the same identity to recover the remaining weights, in decreasing order of $|C_U|$.

Suppose next that $V_a=\{u,v\}$. If $u$ and $v$ have different neighbours of singleton colour, there is a singleton colour $b$ with $S_b=\{u\}$ after swapping $u$ and $v$ if necessary. By~\eqref{eq:anchor-gram} and~\eqref{eq:colour-pair-counts},
\begin{equation*}
\deg(u)=\frac1{M_a(b,b)}, \quad \deg(v)=\sum_{c\in[m]}e_{ac}-\deg(u).
\end{equation*}
In this case, we put $u$ and $v$ in separate parts.

Now suppose that $u$ and $v$ have the same neighbours of singleton colour. By Condition~(iii), they have a common neighbour of singleton colour $b$. By~\eqref{eq:anchor-gram}, $M_a(b,b)=1/\deg(u)+1/\deg(v)$. Combining this identity with~\eqref{eq:colour-pair-counts}, we obtain
\begin{equation*}
\deg(u)+\deg(v)=\sum_{c\in[m]}e_{ac}, \quad \deg(u)\deg(v)=\frac{\sum_{c\in[m]}e_{ac}}{M_a(b,b)}.
\end{equation*}
From the above equations, we recover $\deg(u)$ and $\deg(v)$, up to order, as the roots of a quadratic polynomial. If the degrees differ, we put $u$ and $v$ in separate parts and distinguish the parts by their degrees. If the degrees are equal, the sets $\mathcal N(u)\setminus\{u,v\}$ and $\mathcal N(v)\setminus\{u,v\}$ have the same size, since each neighbourhood loses exactly one vertex when $u\sim v$ and neither changes otherwise. Their symmetric difference has even size and, by Condition~(iii), has at most one element. The two sets are therefore equal, and we put $u$ and $v$ in a single part. In each case, we recover the weights of the parts from the degrees.

If $V_a=\{u\}$, we take $V_a$ as a single part. By~\eqref{eq:colour-pair-counts}, we have $\deg(u)=\sum_{b\in[m]}e_{ab}$, from which we recover the weight of this part.

\medskip
\textbf{Step 4. Recover the edges joining vertices of different colours.}
Let $a,b$ be distinct colours with $V_a,V_b\ne\varnothing$. By Step~3, adjacency is constant on $U\times W$ for every part $U$ of $V_a$ and every part $W$ of $V_b$. Let $B_{ab}$ be the matrix with rows indexed by the parts of $V_a$ and columns indexed by the parts of $V_b$. We set $B_{ab}(U,W)=1$ if there is an edge between $U$ and $W$, and $B_{ab}(U,W)=0$ otherwise. For parts $U$ of $V_a$ and singleton colours $c$, we define
\begin{equation*}
s_a(U)=|U|, \quad t_a(c)(U)=w_U\,\mathds{1}_{\{U\subseteq\mathcal N(x_c)\}}.
\end{equation*}
We recover these vectors from Steps~2 and~3. If $|V_a|=1$, the indicator in the definition of $t_a(c)$ is $e_{ac}$.

For singleton colours $c,d$, by grouping the terms in~\eqref{eq:word-sum} according to the parts containing the vertices of colours $a$ and $b$, we obtain
\begin{equation}\label{eq:cross-colour-word-probabilities}
\begin{aligned}
2|E|p(a,b)&=s_a^\mathsf{T}B_{ab}s_b,\\
2|E|p(c,a,b)&=t_a(c)^\mathsf{T}B_{ab}s_b,\\
2|E|p(a,b,d)&=s_a^\mathsf{T}B_{ab}t_b(d),\\
2|E|p(c,a,b,d)&=t_a(c)^\mathsf{T}B_{ab}t_b(d).
\end{aligned}
\end{equation}
For instance, the last identity follows by grouping the summands in
\begin{equation*}
2|E|p(c,a,b,d)=\sum_{u\in V_a}\sum_{v\in V_b}\frac{\mathds{1}_{\{x_c\sim u\}}\mathds{1}_{\{u\sim v\}}\mathds{1}_{\{v\sim x_d\}}}{\deg(u)\deg(v)}.
\end{equation*}

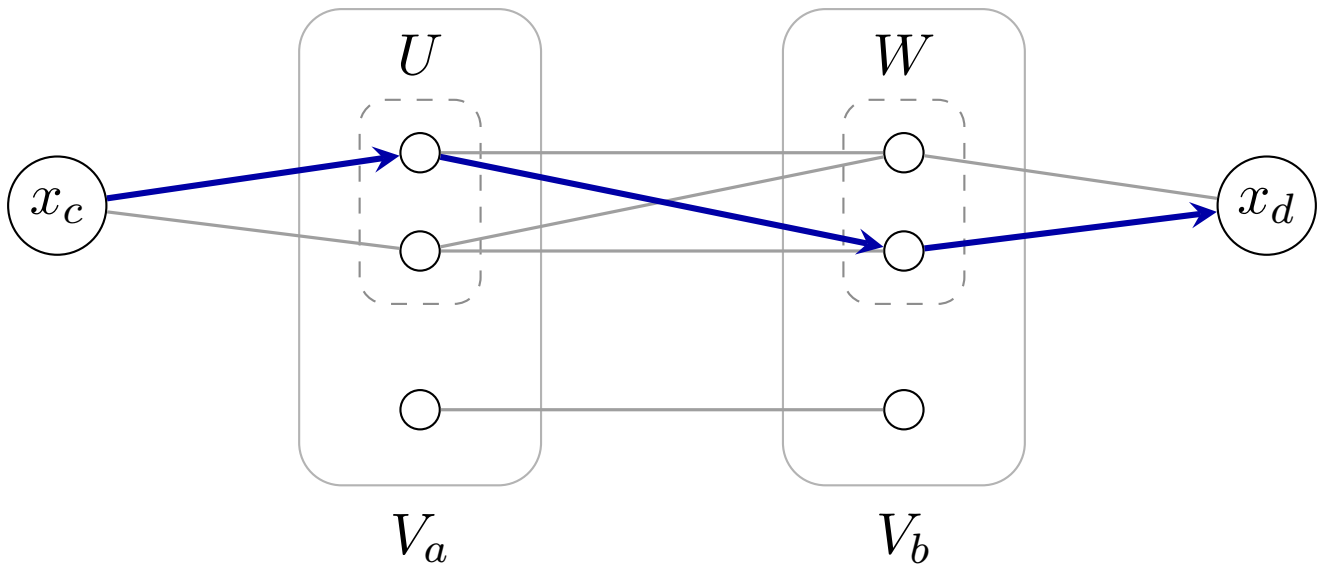
\begin{figure}[ht]
\centering
\begin{tikzpicture}[
    x=1cm,y=1cm,
    present/.style={draw=blue!65!black,line width=1.15pt,->,>=stealth},
    other/.style={draw=gray!75,line width=.6pt},
    vertex/.style={circle,draw=black,fill=white,inner sep=1pt,minimum size=6.5mm,font=\small},
    dot/.style={circle,draw=black,fill=white,inner sep=0pt,minimum size=2.6mm}
]
  \draw[gray!60,rounded corners=8pt] (-2.4,-1.35) rectangle (-0.8,1.8);
  \draw[gray!60,rounded corners=8pt] (0.8,-1.35) rectangle (2.4,1.8);
  \node[font=\small] at (-1.6,-1.7) {$V_a$};
  \node[font=\small] at (1.6,-1.7) {$V_b$};
  \draw[dashed,gray!90,rounded corners=5pt] (-2.0,-0.15) rectangle (-1.2,1.2);
  \draw[dashed,gray!90,rounded corners=5pt] (1.2,-0.15) rectangle (2.0,1.2);
  \node[font=\small] at (-1.6,1.5) {$U$};
  \node[font=\small] at (1.6,1.5) {$W$};
  \node[dot] (u1) at (-1.6,0.85) {};
  \node[dot] (u2) at (-1.6,0.2) {};
  \node[dot] (u3) at (-1.6,-0.85) {};
  \node[dot] (v1) at (1.6,0.85) {};
  \node[dot] (v2) at (1.6,0.2) {};
  \node[dot] (v3) at (1.6,-0.85) {};
  \node[vertex] (xc) at (-4,0.5) {$x_c$};
  \node[vertex] (xd) at (4,0.5) {$x_d$};
  \draw[other] (xc)--(u2) (u1)--(v1) (u2)--(v1) (u2)--(v2) (u3)--(v3) (v1)--(xd);
  \draw[present] (xc)--(u1);
  \draw[present] (u1)--(v2);
  \draw[present] (v2)--(xd);
\end{tikzpicture}
\caption{Vertices $x_c$ and $x_d$ of singleton colours $c$ and $d$, and colour classes $V_a$ and $V_b$ with parts $U$ and $W$ (dashed); only the edges joining $x_c$ to $V_a$, $V_a$ to $V_b$, and $V_b$ to $x_d$ are drawn. We have $(Y_j,\ldots,Y_{j+3})=(c,a,b,d)$ exactly when $(X_j,\ldots,X_{j+3})$ is a path $(x_c,u,v,x_d)$ with $u\in V_a$ and $v\in V_b$. Here there are four such paths, one for each $u\in U$ and $v\in W$, and the bold path is one of them. Grouping them by parts, we obtain $2|E|p(c,a,b,d)=t_a(c)^\mathsf{T}B_{ab}t_b(d)=w_Uw_W$.}
\label{fig:cross}
\end{figure}

We next show that we can recover $B_{ab}$ from the identities in~\eqref{eq:cross-colour-word-probabilities}. If $|V_a|\le2$, let $H_a$ be the space of all real vectors indexed by the parts of $V_a$. If $|V_a|=3$, let $H_a$ be the span of the vectors $(\mathds{1}_{\{U\subseteq\mathcal N(x_c)\}})_U$ over all singleton colours $c$. In the latter case, consider a nonzero column of $B_{ab}$, indexed by a part $W$ of $V_b$, and a vertex $x\in W$. By Condition~(iv), there is a singleton colour $c$ with $\mathcal N(x)\cap V_a=\mathcal N(x_c)\cap V_a$, and the column is $(\mathds{1}_{\{U\subseteq\mathcal N(x_c)\}})_U$. Thus every column of $B_{ab}$ belongs to $H_a$. Since $B_{ba}=B_{ab}^\mathsf{T}$, every row, viewed as a column vector, belongs to $H_b$.

We claim that the only $z\in H_a$ satisfying
\begin{equation}\label{eq:orthogonality}
s_a^\mathsf{T}z=0, \quad t_a(c)^\mathsf{T}z=0\quad\text{for every singleton colour $c$}
\end{equation}
is $z=0$. If the partition of $V_a$ has one part, we obtain $z=0$ from the first equality and $s_a\ne0$. If $|V_a|=2$ and the partition has two parts, then $s_a=(1,1)^\mathsf{T}$. If the two vertices have different neighbours of singleton colour, some $t_a(c)$ has exactly one nonzero entry. If they have the same neighbours of singleton colour, their degrees differ by Step~3. For a common neighbour $x_c$ of singleton colour, which exists by Condition~(iii), the two entries of $t_a(c)$ are then distinct. In both cases we have a vector $t_a(c)$ linearly independent of $s_a$, and we obtain $z=0$ from~\eqref{eq:orthogonality}. Finally, if $|V_a|=3$, we write $z=\sum_c\lambda_c(\mathds{1}_{\{U\subseteq\mathcal N(x_c)\}})_U$ with real numbers $\lambda_c$. Then
\begin{equation*}
\sum_c\lambda_c\,t_a(c)^\mathsf{T}z=\sum_U w_U z(U)^2.
\end{equation*}
Since $t_a(c)^\mathsf{T}z=0$ for every $c$, we obtain $\sum_U w_U z(U)^2=0$. Since every $w_U$ is positive, we have $z=0$.

Consider two graphs with good colourings and the same stationary probabilities of colour words of length at most four. By Steps~1--3, for each colour $a$, there is a bijection between the sets $V_a$ of the two graphs that preserves adjacency to $x_b$ for every singleton colour $b$ and, when $|V_a|\le2$, also preserves degrees. Since the parts in Step~3 are defined through adjacency to vertices of singleton colour and, when $|V_a|=2$, through degrees, such a bijection maps parts to parts. We call parts matched in this way corresponding parts. The two graphs have the same number of edges by Step~1, and corresponding parts have the same sizes and weights by Step~3. For each singleton colour $c$, the parts in which $x_c$ has neighbours correspond in the two graphs. Hence the vectors $s_a$ and $t_a(c)$ and the spaces $H_a$ agree for the two graphs.

For distinct colours $a,b$ with $V_a,V_b\ne\varnothing$, let $B'_{ab}$ be the matrix $B_{ab}$ for the second graph, with its rows and columns indexed by the corresponding parts of the first graph. The columns of $B_{ab}$ and $B'_{ab}$ belong to $H_a$, and their rows, viewed as column vectors, belong to $H_b$. For $g=s_b$ or $g=t_b(d)$ with $d$ a singleton colour, the vector $z=(B_{ab}-B'_{ab})g$ belongs to $H_a$. Subtracting the identities in~\eqref{eq:cross-colour-word-probabilities} for the two graphs, we obtain $s_a^\mathsf{T}z=t_a(c)^\mathsf{T}z=0$ for every singleton colour $c$. By the claim above, $z=0$, that is, $B_{ab}g=B'_{ab}g$ for all these choices of $g$. Thus each row of $B_{ab}-B'_{ab}$, viewed as a column vector, satisfies both conditions in~\eqref{eq:orthogonality} with $a$ replaced by $b$. Applying the claim with $a$ replaced by $b$ to each row, we obtain $B_{ab}=B'_{ab}$. Hence every bijection matching corresponding parts preserves the edges joining vertices of different colours.

\medskip
\textbf{Step 5. Recover the edges joining vertices of the same colour.}
There are $e_{aa}/2$ edges within $V_a$, since each of them contributes two ordered pairs to $e_{aa}$. If $|V_a|\le2$, we recover all edges within $V_a$ from this number. Suppose that $|V_a|=3$. For each part $\{u\}$ of size one, the degree of $u$ in the subgraph induced by $V_a$ is equal to
\begin{equation*}
d_a(u)=\frac1{w_{\{u\}}}-\sum_{v\notin V_a}\mathds{1}_{\{u\sim v\}}.
\end{equation*}
We know the first term from Step~3 and the second from Step~4. If the partition has three parts, then for $\{u,v,w\}=V_a$ we have
\begin{equation*}
\mathds{1}_{\{u\sim v\}}=\frac{d_a(u)+d_a(v)-d_a(w)}2.
\end{equation*}
If the partition has two parts, let $\{u\}$ be the part of size one. From $d_a(u)$, we recover which vertices of the other part are adjacent to $u$, up to a permutation of those vertices. The number of edges within that part is equal to $e_{aa}/2-d_a(u)$. If the partition has one part, we recover the graph on the three vertices, up to permutation, from the number of edges.

Since Step~4 applies to every bijection matching corresponding parts, in each case we can choose such a bijection between the sets $V_a$ of the two graphs that also preserves the edges within $V_a$. Combining these bijections over all colours $a$, we obtain a bijection between the vertex sets of the two graphs. It preserves the edges within each $V_a$ by construction, and the edges joining vertices of different colours by Step~4. Hence the two graphs are isomorphic.
\end{proof}

\section{Lower bounds and proof of the main theorem}\label{sec:lower}

To prove the lower bounds, we construct a family of pairwise nonisomorphic bipartite graphs $G_t$ and compare the laws of $Y$ under independent uniform colourings of these graphs. For consecutive indices $t,t+1$, a Godsil--McKay switch on four vertices of $G_t$ (see Section~\ref{sec:switch} below) produces a graph isomorphic to $G_{t+1}$. For a fixed colouring in which the four vertices have the same colour, the switch preserves the law of $Y$ when the walk starts at a vertex outside the switching set. In Section~\ref{sec:main-proof}, we combine these results with those of Section~\ref{sec:upper} to prove Theorem~\ref{thm:main}.
\subsection{Construction of the graphs}\label{sec:graphs}

Let $b_{ij}$, $1\le i<j\le4$, be six vertices, which we identify with the edges $\{i,j\}$ of the complete graph on $\{1,2,3,4\}$. Let $r\in[4]$. A \textbf{plus vertex of type $r$} is a vertex $v$ with
\begin{equation*}
\mathcal N(v)=\{b_{ij}:r\in\{i,j\}\},
\end{equation*}
which corresponds to the three edges incident to $r$. A \textbf{minus vertex of type $r$} is a vertex $v$ with
\begin{equation*}
\mathcal N(v)=\{b_{ij}:r\notin\{i,j\}\},
\end{equation*}
which corresponds to the three edges of the triangle on $\{1,2,3,4\}\setminus\{r\}$; see Figure~\ref{fig:switch}. We refer to $+$ and $-$ as the signs of these vertices.

For all sufficiently large $n$, we choose positive integers $k_1,\ldots,k_4$ that differ by at most one and sum to $n-6$, and we put $k=\min_{1\le i\le4}k_i=\lfloor(n-6)/4\rfloor$. Let $\mathcal T_n$ be the set of integers $t$ with $\lceil k/4\rceil\le t\le\lfloor k/3\rfloor$. It consists of consecutive integers and has at least $k/12-1$ elements. For each $t\in\mathcal T_n$, let $G_t$ be the bipartite graph with one part consisting of the six vertices $b_{ij}$ and the other part consisting of $k_r-t$ plus vertices and $t$ minus vertices of type $r$ for each $r\in[4]$. The graph has $6+\sum_{i=1}^4 k_i=n$ vertices. Each plus or minus vertex has degree three. The vertex $b_{ij}$ is adjacent to the plus vertices of types $i$ and $j$ and to the minus vertices of the two other types, so
\begin{equation*}
\deg(b_{ij})=(k_i-t)+(k_j-t)+2t=k_i+k_j.
\end{equation*}
Since $1\le t\le k/3<k_r$ for each $r$, every type has at least one plus vertex and at least one minus vertex. All plus vertices of a given type share a neighbourhood, and for $i<j$, the plus vertices of types $i$ and $j$ share the neighbour $b_{ij}$. Hence all plus vertices lie in the same connected component. Each $b_{ij}$ has a plus neighbour, and each minus vertex has a neighbour among the $b_{ij}$. Thus $G_t$ is connected.

For sufficiently large $n$, each $b_{ij}$ has degree at least $2k>3$, so the vertices of degree three are exactly the plus and minus vertices. The eight neighbourhoods of plus and minus vertices of the four types are distinct, since they correspond to the four sets of edges incident to a vertex and the four triangles of the complete graph on $\{1,2,3,4\}$. Thus two vertices of degree three have the same neighbourhood exactly when they have the same type and the same sign. In particular, the vertices with the same neighbourhood as a plus vertex of type $i$ are the $k_i-t$ plus vertices of type $i$, and those with the same neighbourhood as a minus vertex are the $t$ minus vertices of its type. Since $t\le k/3<k_i-t$ for each $i$, we have
\begin{equation*}
\max_{v:\,\deg(v)=3}\big|\{u\in V(G_t):\mathcal N(u)=\mathcal N(v)\}\big|=\left(\max_{1\le i\le4}k_i\right)-t.
\end{equation*}
The left-hand side is invariant under graph isomorphism, and the right-hand side is strictly decreasing in $t$. Hence the graphs $G_t$, $t\in\mathcal T_n$, are pairwise nonisomorphic.
\subsection{Laws of the colour observation process}\label{sec:switch}

\subsubsection{Switching with a fixed colouring}
Fix $t$ with $t,t+1\in\mathcal T_n$. We choose a plus vertex $v_i$ of each type $i$ in $G_t$ and put $S=\{v_1,\ldots,v_4\}$. The set $S$ is independent, and every neighbour of a vertex in $S$ is one of the six vertices $b_{ij}$.
For each $1\le i<j\le4$, we replace the neighbours $\{v_i,v_j\}$ of $b_{ij}$ in $S$ by $S\setminus\{v_i,v_j\}$.
Since $S$ is independent and every vertex outside $S$ has either no neighbour or exactly two neighbours in $S$, this operation is an instance of \textbf{Godsil--McKay switching}~\cite[Construction~2.1]{GM1982}.

\begin{figure}[ht]
\centering
\begin{tikzpicture}[
    x=1cm,y=1cm,
    present/.style={draw=blue!65!black,line width=1.15pt},
    absent/.style={draw=gray!75,densely dashed,line width=.6pt},
    index/.style={circle,draw=black,fill=white,inner sep=1pt,minimum size=5mm,font=\small}
]
\begin{scope}
  \coordinate (a) at (0,.88);
  \coordinate (b) at (0,2.25);
  \coordinate (c) at (-1.38,-.05);
  \coordinate (d) at (1.38,-.05);
  \draw[absent] (b)--(c)--(d)--cycle;
  \draw[present] (a)--(b) (a)--(c) (a)--(d);
  \node[index] at (a) {$1$};
  \node[index] at (b) {$2$};
  \node[index] at (c) {$3$};
  \node[index] at (d) {$4$};
  \node at (0,-.65) {Before switching};
\end{scope}
\begin{scope}[xshift=5.3cm]
  \coordinate (a) at (0,.88);
  \coordinate (b) at (0,2.25);
  \coordinate (c) at (-1.38,-.05);
  \coordinate (d) at (1.38,-.05);
  \draw[absent] (a)--(b) (a)--(c) (a)--(d);
  \draw[present] (b)--(c)--(d)--cycle;
  \node[index] at (a) {$1$};
  \node[index] at (b) {$2$};
  \node[index] at (c) {$3$};
  \node[index] at (d) {$4$};
  \node at (0,-.65) {After switching};
\end{scope}
\end{tikzpicture}
\caption{The neighbours of $v_1$ before and after switching. The edge $\{i,j\}$ of the complete graph represents $b_{ij}$, and a solid edge indicates that $v_1$ is adjacent to $b_{ij}$, and a dashed edge that it is not.}
\label{fig:switch}
\end{figure}
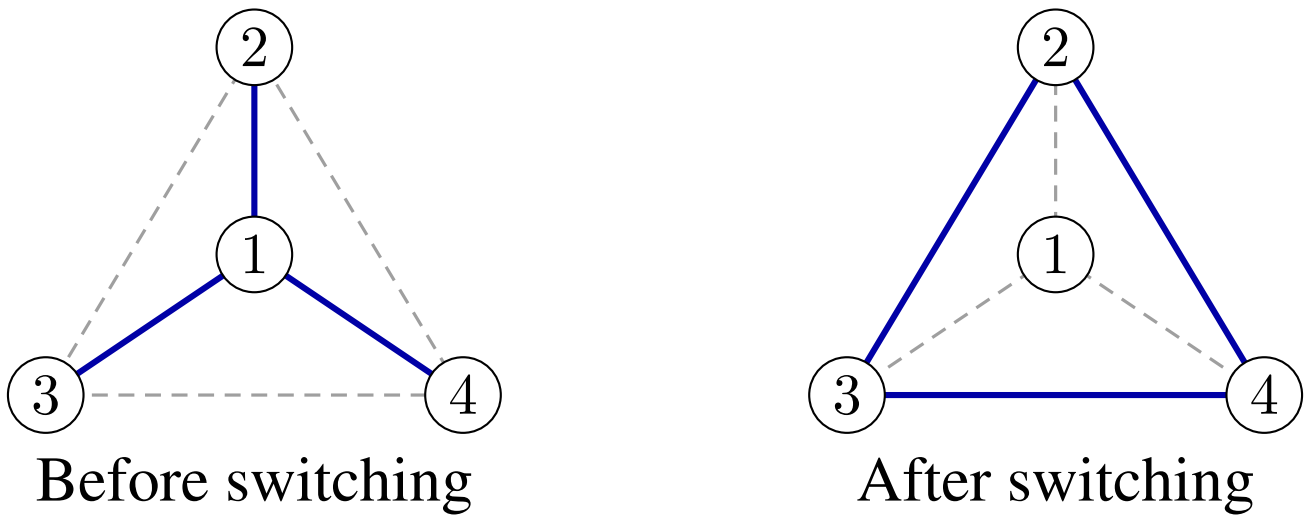

After switching, each $v_r$ has neighbourhood $\{b_{ij}:r\notin\{i,j\}\}$, as illustrated for $v_1$ in Figure~\ref{fig:switch}.
Thus $v_r$ becomes a minus vertex of type $r$. No other plus or minus vertex changes its neighbourhood, so the switched graph has $k_r-(t+1)$ plus vertices and $t+1$ minus vertices of each type $r$. Hence the switched graph is isomorphic to $G_{t+1}$ by an isomorphism fixing the vertices $b_{ij}$.

Let $A$ and $A'$ be the adjacency matrices before and after switching, indexed by the same vertex set.
We define the symmetric matrix $Q$ by
\begin{equation*}
Q(x,y)=
\begin{cases}
\tfrac12-\mathds{1}_{\{x=y\}}, & x,y\in S,\\
\mathds{1}_{\{x=y\}}, & \text{otherwise}.
\end{cases}
\end{equation*}
On the coordinates indexed by $S$, the matrix $Q$ fixes constant vectors and acts as multiplication by $-1$ on vectors whose coordinates sum to zero. Hence $Q^{-1}=Q$. For $x\in S$ and $y\notin S$, we have
\begin{equation*}
(QAQ)(x,y)=(QA)(x,y)=\tfrac12|\mathcal N(y)\cap S|-A(x,y),
\end{equation*}
where $\mathcal N(y)$ is the neighbourhood of $y$ before switching.
Since $|\mathcal N(b_{ij})\cap S|=2$ and every other $y\notin S$ has no neighbour in $S$, this entry is equal to $1-A(x,y)$ if $y=b_{ij}$ and zero for every other $y\notin S$.
The entries indexed by two vertices in $S$ are zero since $S$ is independent, and those indexed by two vertices outside $S$ agree with $A$.
These are exactly the entries of $A'$, and since $QAQ$ and $A'$ are symmetric, we obtain $A'=QAQ$.

The switch preserves every vertex degree: each $v_r$ has three neighbours before and after switching, and each $b_{ij}$ exchanges its two neighbours in $S$ for the other two vertices of $S$.
Let $D$ be the common diagonal degree matrix.
Since all vertices in $S$ have degree three and $Q$ acts as the identity outside $S$, we have $DQ=QD$.
The transition matrices $P$ and $P'$ before and after switching satisfy
\begin{equation}\label{eq:switch-transition}
P'=D^{-1}A'=QD^{-1}AQ=QPQ.
\end{equation}

We start the walk at $\rho=b_{12}$ in both graphs.
We fix a colouring $\xi$ that is constant on $S$.
For $a\in[m]$, let $I_a$ be the diagonal matrix with $I_a(x,x)=\mathds{1}_{\{\xi(x)=a\}}$.
Since the diagonal entries of $I_a$ indexed by $S$ are all equal and $Q$ acts as the identity outside $S$, we have $I_aQ=QI_a$.
Let $\boldsymbol e_\rho$ be the unit vector at $\rho$ and $\boldsymbol 1$ the vector of ones.
Since $\rho\notin S$, we have $Q\boldsymbol e_\rho=\boldsymbol e_\rho$, and since every row of $Q$ sums to one, we have $Q\boldsymbol 1=\boldsymbol 1$.
For a colour word $(a_0,\ldots,a_\ell)$ with $\ell\ge1$, we obtain
\begin{equation}\label{eq:switch}
\boldsymbol e_\rho^\mathsf{T}I_{a_0}P'I_{a_1}\cdots P'I_{a_\ell}\boldsymbol 1
=\boldsymbol e_\rho^\mathsf{T}Q I_{a_0}PI_{a_1}\cdots PI_{a_\ell}Q\boldsymbol 1=\boldsymbol e_\rho^\mathsf{T}I_{a_0}PI_{a_1}\cdots PI_{a_\ell}\boldsymbol 1.
\end{equation}
For the first equality, we substitute~\eqref{eq:switch-transition} and use $I_aQ=QI_a$ and $Q^{-1}=Q$, so that $QI_aQ=I_a$ for every inner factor.
For the second, we use the symmetry of $Q$, $Q\boldsymbol e_\rho=\boldsymbol e_\rho$ and $Q\boldsymbol 1=\boldsymbol 1$.
The first and last expressions are the probabilities of observing the colour word at times $0,\ldots,\ell$ for walks started at $\rho$, after and before switching, respectively.
For $\ell=0$, both probabilities are equal to $\mathds{1}_{\{\xi(\rho)=a_0\}}$, since the walk starts at $\rho$ in both graphs.
Since the law of $Y$ is determined by these probabilities, it is the same before and after switching.
\subsubsection{Averaging over the colouring}
Throughout, the walk on $G_t$, $t\in\mathcal T_n$, starts at $\rho=b_{12}$. We denote expectation and variance under $\P_{G_t,\rho}$ by $\E_{G_t,\rho}$ and $\Var_{G_t,\rho}$, and we let $\mu_t$ be the law of $Y$ under $\P_{G_t,\rho}$. Let $\mathcal S_t^+$ be the family of sets of size four formed by choosing one plus vertex of each type in $G_t$, and define $\mathcal S_t^-$ using minus vertices. Thus $\mathcal S_t^+$ consists of the possible sets $S$ in the switching above. For each sign, let $Z_t^\pm$ be the number of monochromatic sets in $\mathcal S_t^\pm$. Since each set is monochromatic with probability $m^{-3}$, we have
\begin{equation}\label{eq:monochromatic-count-mean}
\E_{G_t,\rho} Z_t^\pm=|\mathcal S_t^\pm|m^{-3}.
\end{equation}
Let $\widetilde\mu_t^\pm$ be the average, over $S\in\mathcal S_t^\pm$, of the law of $Y$ under $\P_{G_t,\rho}$ conditional on $S$ being monochromatic. For every bounded measurable function $f$ on $[m]^{\Z_+}$, we have
\begin{equation}\label{eq:weighted-observation-law}
\int_{[m]^{\Z_+}} f(y)\,\mathrm d\widetilde\mu_t^\pm(y)
=\frac{1}{|\mathcal S_t^\pm|}\sum_{S\in\mathcal S_t^\pm}\E_{G_t,\rho}[f(Y)\mid S\text{ is monochromatic}]=\frac{\E_{G_t,\rho}[Z_t^\pm f(Y)]}{\E_{G_t,\rho} Z_t^\pm}.
\end{equation}
For the last equality, we write each conditional expectation as $m^3\,\E_{G_t,\rho}[f(Y)\mathds{1}_{\{S\text{ is monochromatic}\}}]$, sum over $S$, and use~\eqref{eq:monochromatic-count-mean}.

For $t$ with $t,t+1\in\mathcal T_n$, we fix $S\in\mathcal S_t^+$ and $S'\in\mathcal S_{t+1}^-$.
After switching on $S$ as above, we map the vertex of type $i$ in $S$ to the vertex of type $i$ in $S'$, and we match the remaining plus and minus vertices by type and sign. We obtain an isomorphism from the switched graph to $G_{t+1}$ that fixes every $b_{ij}$, including $\rho$.
Under $\P_{G_t,\rho}$, conditional on $S$ being monochromatic, the colouring transported by the isomorphism has the law of $\xi$ under $\P_{G_{t+1},\rho}$ conditional on $S'$ being monochromatic, since the isomorphism maps $S$ onto $S'$ and the colours of distinct vertices are independent and uniform. For each fixed colouring that is constant on $S$, the laws of $Y$ before and after switching agree by~\eqref{eq:switch}, and since the isomorphism fixes $\rho$, the law of $Y$ after switching is the law of $Y$ on $G_{t+1}$ with the transported colouring. Averaging with respect to the conditional law of the colouring, we find that the law of $Y$ under $\P_{G_t,\rho}$ conditional on $S$ being monochromatic is equal to the law of $Y$ under $\P_{G_{t+1},\rho}$ conditional on $S'$ being monochromatic. Averaging over $S\in\mathcal S_t^+$ and $S'\in\mathcal S_{t+1}^-$, we obtain
\begin{equation}\label{eq:biased-equality}
\widetilde\mu_t^+=\widetilde\mu_{t+1}^-.
\end{equation}
We call this law the common law of $Y$ for $G_t$ and $G_{t+1}$.

\subsubsection{Variance of the number of monochromatic sets}
By~\eqref{eq:weighted-observation-law}, $\widetilde\mu_t^\pm$ is the law of $Y$ when $\P_{G_t,\rho}$ is reweighted by $Z_t^\pm/\E_{G_t,\rho} Z_t^\pm$, so it is close to $\mu_t$ when this ratio has small variance.
For fixed $t\in\mathcal T_n$ and sign, we choose $S,S'$ independently and uniformly from $\mathcal S_t^\pm$, independently of the colouring, and let $R=|S\cap S'|$. We write $\P(R=r)$ for probabilities under these choices of $S,S'$.
Given $S,S'$, the probability that both sets are monochromatic is $m^{-6}$ if $R=0$.
If $R=r\ge1$, both sets are monochromatic exactly when their union is monochromatic.
Since their union has $8-r$ vertices, this event has probability $m^{r-7}$.
Expanding $(Z_t^\pm)^2$ as a sum over ordered pairs of sets and dividing by $|\mathcal S_t^\pm|^2$, we obtain
\begin{equation}\label{eq:second-moment}
\frac{\E_{G_t,\rho}[(Z_t^\pm)^2]}{|\mathcal S_t^\pm|^2}=\P(R=0)m^{-6}+\sum_{r=1}^4\P(R=r)m^{r-7}.
\end{equation}
Since $t\in\mathcal T_n$, both $t$ and $k_i-t$ are at least $k/4$ for each type $i$. To sample uniformly from $\mathcal S_t^\pm$, we choose one vertex of sign $\pm$ from each type, independently and uniformly within each type. Hence the probability that $S$ and $S'$ contain the same vertex in each of $r$ specified types is at most $(4/k)^r$. By the union bound, $\P(R=r)\le\binom4r(4/k)^r$.

By~\eqref{eq:monochromatic-count-mean}, we have $(\E_{G_t,\rho}Z_t^\pm)^2/|\mathcal S_t^\pm|^2=m^{-6}$. Dividing~\eqref{eq:second-moment} by $m^{-6}$ and subtracting $1=\sum_{r=0}^4\P(R=r)$, we obtain the identity in~\eqref{eq:variance} below, in which the term with $r=1$ vanishes. Using the bound on $\P(R=r)$ and $k=\lfloor(n-6)/4\rfloor$, we then obtain
\begin{equation}\label{eq:variance}
\frac{\Var_{G_t,\rho}(Z_t^\pm)}{(\E_{G_t,\rho} Z_t^\pm)^2}
=\sum_{r=2}^4\P(R=r)(m^{r-1}-1)
\le C_0\left(\frac{m}{n^2}+\frac{m^2}{n^3}+\frac{m^3}{n^4}\right)
\end{equation}
for some constant $C_0\in (0,\infty)$, uniformly over $t\in\mathcal T_n$ and both signs.
Since $\P(R=4)=1/|\mathcal S_t^\pm|$, the term with $r=4$ equals $(1-m^{-3})/\E_{G_t,\rho} Z_t^\pm$, and $\E_{G_t,\rho} Z_t^\pm$ is of order $n^4/m^3$. Thus the ratio in~\eqref{eq:variance} stays bounded exactly when $m/n^{4/3}$ stays bounded.
\subsection{Proof of Theorem \ref{thm:main}}\label{sec:main-proof}

\begin{proof}[Proof of Theorem~\ref{thm:main}]
\textbf{Step 1. Reconstruction when $m/n^{4/3}\to\infty$.}
For $y\in[m]^{\Z_+}$, we consider the limits of the frequencies of the colour words of length at most four along $y$, defined as in~\eqref{eq:word-frequency} with $Y$ replaced by $y$. We call a connected simple $n$-vertex graph with a good colouring a candidate for $y$ if all these limits exist and each of them is equal to the stationary probability of the corresponding word for that graph and colouring. If there is a candidate for $y$, we let $\widehat{G}$ be its isomorphism class. Otherwise, we let $\widehat{G}$ be a fixed isomorphism class.
By Proposition~\ref{prop:short}, all candidates for $y$ are isomorphic, so $\widehat{G}$ does not depend on the choice of candidate.
There are finitely many graphs and colourings on a fixed set of $n$ vertices, and the limits are measurable on the event that they exist.
Thus $\widehat{G}$ is a function of $Y$ alone, and hence a measurable reconstruction rule in the sense of Definition~\ref{def:risk}.

By~\eqref{eq:word-frequency}, for every starting vertex and every colouring $\xi$, the limits along $Y$ almost surely exist and are equal to the stationary probabilities of the corresponding words on $G$ with that colouring.
Hence, if $\xi$ is good, then $G$ is almost surely a candidate for $Y$, and by Proposition~\ref{prop:short}, we have $\widehat{G}=[G]$.
Consequently,
\begin{equation*}
\P_{G,\rho}(\widehat{G}\ne[G])\le \P_{G,\rho}(\xi\text{ is not good}).
\end{equation*}
By Lemma~\ref{lem:good}, the right-hand side tends to zero uniformly over $G$ and $\rho$. Since $\mathcal R_{n,m}$ in~\eqref{eq:risk} is at most the supremum of the left-hand side over $G$ and $\rho$, we obtain that $\mathcal R_{n,m}\to0$.

\medskip
\textbf{Step 2. A positive lower bound when $m\le Bn^{4/3}$.}
We fix $B>0$ and a reconstruction rule $\widehat{G}=g(Y,\vartheta)$.
We use the pairwise nonisomorphic graphs $G_t$, $t\in\mathcal T_n$, from Section~\ref{sec:graphs} and the laws $\mu_t$ and $\widetilde\mu_t^\pm$ from Section~\ref{sec:switch}.
For $y\in[m]^{\Z_+}$ and $t\in\mathcal T_n$, we define
\begin{equation*}
f_t(y):=\int_0^1 \mathds{1}_{\{g(y,u)=[G_t]\}}\,\mathrm du.
\end{equation*}
Since $\vartheta$ is uniform on $[0,1]$ and independent of $Y$, we have
\begin{equation}\label{eq:rule-success}
\P_{G_t,\rho}(\widehat{G}=[G_t])=\int_{[m]^{\Z_+}} f_t(y)\,\mathrm d\mu_t(y).
\end{equation}
The classes $[G_t]$ are pairwise distinct, so for each $y$ and $u$, the class $g(y,u)$ is equal to at most one of them. Hence, for each $y$, we have
\begin{equation}\label{eq:rule-class-sum}
\sum_{t\in\mathcal T_n}f_t(y)\le1.
\end{equation}
Let $t$ satisfy $t,t+1\in\mathcal T_n$. By~\eqref{eq:biased-equality}, the laws $\widetilde\mu_t^+$ and $\widetilde\mu_{t+1}^-$ are both equal to the common law of $Y$ for $G_t$ and $G_{t+1}$. Integrating $2-f_t-f_{t+1}\ge1$ with respect to this law, we obtain
\begin{equation}\label{eq:common-law-error}
1\le \int_{[m]^{\Z_+}} (1-f_t(y))\,\mathrm d\widetilde\mu_t^+(y)+\int_{[m]^{\Z_+}} (1-f_{t+1}(y))\,\mathrm d\widetilde\mu_{t+1}^-(y).
\end{equation}
By~\eqref{eq:rule-success} and $(1-f_t)^2\le1-f_t$, we have $\E_{G_t,\rho}[(1-f_t(Y))^2]\le\P_{G_t,\rho}(\widehat{G}\ne[G_t])$.
Applying the Cauchy--Schwarz inequality to~\eqref{eq:weighted-observation-law} with $f=1-f_t$, we obtain, for each sign,
\begin{equation}\label{eq:weighted-rule-error}
\int_{[m]^{\Z_+}} (1-f_t(y))\,\mathrm d\widetilde\mu_t^\pm(y)\le\left(\frac{\E_{G_t,\rho}[(Z_t^\pm)^2]}{(\E_{G_t,\rho} Z_t^\pm)^2}\,\P_{G_t,\rho}(\widehat{G}\ne[G_t])\right)^{1/2}.
\end{equation}
When $m\le Bn^{4/3}$, we have $m/n^2\le B$, $m^2/n^3\le B^2$ and $m^3/n^4\le B^3$. Since the ratio in~\eqref{eq:weighted-rule-error} is equal to $1+\Var_{G_t,\rho}(Z_t^\pm)/(\E_{G_t,\rho} Z_t^\pm)^2$, we obtain from~\eqref{eq:variance} that it is at most $C_1$, where $C_1=1+C_0(B+B^2+B^3)$.
Combining~\eqref{eq:common-law-error} and~\eqref{eq:weighted-rule-error}, with the sign $+$ at $t$ and the sign $-$ at $t+1$, we obtain
\begin{equation*}
1\le C_1^{1/2}\Bigl(\P_{G_t,\rho}(\widehat{G}\ne[G_t])^{1/2}+\P_{G_{t+1},\rho}(\widehat{G}\ne[G_{t+1}])^{1/2}\Bigr),
\end{equation*}
and hence
\begin{equation*}
\max\big\{\P_{G_t,\rho}(\widehat{G}\ne[G_t]),\P_{G_{t+1},\rho}(\widehat{G}\ne[G_{t+1}])\big\}\ge \frac1{4C_1}.
\end{equation*}
This bound holds for every reconstruction rule. For all sufficiently large $n$, the set $\mathcal T_n$ contains two consecutive integers, and it follows from~\eqref{eq:risk} that $\mathcal R_{n,m}\ge1/(4C_1)$ whenever $m\le Bn^{4/3}$.
If $m/n^{4/3}$ fails to tend to infinity, there is a subsequence along which $m\le Bn^{4/3}$ for some $B>0$.
Along that subsequence, $\mathcal R_{n,m}\ge1/(4C_1)$ for all sufficiently large $n$, so $\mathcal R_{n,m}$ does not tend to zero.

\medskip
\textbf{Step 3. The error when $m/n^{4/3}\to0$.}
Let
\begin{equation*}
\varepsilon_{n,m}:=\left(\frac{m}{n^2}+\frac{m^2}{n^3}+\frac{m^3}{n^4}\right)^{1/2}.
\end{equation*}
For probability measures $\mu,\nu$ on $[m]^{\Z_+}$, we define their total variation distance by
\begin{equation*}
\|\mu-\nu\|_{\mathrm{TV}}:=\sup_F|\mu(F)-\nu(F)|,
\end{equation*}
where the supremum runs over all measurable subsets $F$ of $[m]^{\Z_+}$.
Applying~\eqref{eq:weighted-observation-law} with $f=\mathds{1}_F$ and using the fact that $\E_{G_t,\rho}[1-Z_t^\pm/\E_{G_t,\rho} Z_t^\pm]=0$, we obtain
\begin{equation*}
\mu_t(F)-\widetilde\mu_t^\pm(F)=\E_{G_t,\rho}\left[\left(1-\frac{Z_t^\pm}{\E_{G_t,\rho} Z_t^\pm}\right)\left(\mathds{1}_{\{Y\in F\}}-\tfrac12\right)\right].
\end{equation*}
Taking the supremum over $F$, we obtain
\begin{equation*}
\|\mu_t-\widetilde\mu_t^\pm\|_{\mathrm{TV}}\le\frac12\E_{G_t,\rho}\left|1-\frac{Z_t^\pm}{\E_{G_t,\rho} Z_t^\pm}\right|\le\frac12\sqrt{C_0}\,\varepsilon_{n,m},
\end{equation*}
where the first inequality holds since $|\mathds{1}_{\{Y\in F\}}-\frac12|=\frac12$, and the second follows from the Cauchy--Schwarz inequality and~\eqref{eq:variance}, since the second moment of $1-Z_t^\pm/\E_{G_t,\rho} Z_t^\pm$ is equal to $\Var_{G_t,\rho}(Z_t^\pm)/(\E_{G_t,\rho} Z_t^\pm)^2$.
Let $C_2=\sqrt{C_0}$. For $t$ with $t,t+1\in\mathcal T_n$, we have $\widetilde\mu_t^+=\widetilde\mu_{t+1}^-$ by~\eqref{eq:biased-equality}, and we obtain from the triangle inequality that
\begin{equation}\label{eq:consecutive-tv}
\|\mu_t-\mu_{t+1}\|_{\mathrm{TV}}\le\|\mu_t-\widetilde\mu_t^+\|_{\mathrm{TV}}+\|\widetilde\mu_{t+1}^--\mu_{t+1}\|_{\mathrm{TV}}\le C_2\varepsilon_{n,m}.
\end{equation}
Since $m/n^{4/3}\to0$, each term in the definition of $\varepsilon_{n,m}$ tends to zero, so $\varepsilon_{n,m}\to0$.

Fix an integer $L\ge1$, and let $t_0=\lceil k/4\rceil$. By Section~\ref{sec:graphs}, $\mathcal T_n$ consists of the integers from $t_0$ to $\lfloor k/3\rfloor$, where $k=\lfloor(n-6)/4\rfloor$, and has at least $k/12-1$ elements. Hence the integers $t_0,\ldots,t_0+L-1$ belong to $\mathcal T_n$ for all sufficiently large $n$.
Since $0\le f_t\le1$, we can write $f_t(y)=\int_0^1\mathds{1}_{\{f_t(y)>s\}}\,\mathrm ds$.
Integrating this identity with respect to $\mu_t$ and $\mu_{t_0}$ and using the definition of total variation distance, we obtain, for $t_0\le t\le t_0+L-1$,
\begin{equation}\label{eq:rule-success-tv}
\left|\int_{[m]^{\Z_+}} f_t(y)\,\mathrm d\mu_t(y)-\int_{[m]^{\Z_+}} f_t(y)\,\mathrm d\mu_{t_0}(y)\right|\le\|\mu_t-\mu_{t_0}\|_{\mathrm{TV}}\le C_2(t-t_0)\varepsilon_{n,m},
\end{equation}
where the second inequality follows by applying~\eqref{eq:consecutive-tv} along the integers from $t_0$ to $t$.
Combining~\eqref{eq:rule-success} with~\eqref{eq:rule-success-tv}, and using $t-t_0\le L$ and~\eqref{eq:rule-class-sum}, we obtain
\begin{equation*}
\begin{aligned}
\frac1L\sum_{t=t_0}^{t_0+L-1}\P_{G_t,\rho}(\widehat{G}=[G_t])
&\le \frac1L\int_{[m]^{\Z_+}}\sum_{t=t_0}^{t_0+L-1}f_t(y)\,\mathrm d\mu_{t_0}(y)+C_2L\varepsilon_{n,m}\\
&\le \frac1L+C_2L\varepsilon_{n,m}.
\end{aligned}
\end{equation*}
For each reconstruction rule, the supremum of the error probability over $G,\rho$ is at least one minus this average success probability.
Taking the infimum over $\widehat{G}$ in~\eqref{eq:risk}, we obtain
\begin{equation*}
\mathcal R_{n,m}\ge1-\frac1L-C_2L\varepsilon_{n,m}
\end{equation*}
for all sufficiently large $n$. Since $\varepsilon_{n,m}\to0$, we have $\liminf_{n\to\infty}\mathcal R_{n,m}\ge1-1/L$. Since $L$ is arbitrary and $\mathcal R_{n,m}\le1$, we conclude that $\mathcal R_{n,m}\to1$.
\end{proof}

\section*{Acknowledgement}
The author was partially supported by the Australian Research Council under grant ARC DP230102209.

\bibliography{refs}
\bibliographystyle{alpha}
\end{document}